\documentclass[11pt]{amsart}

\usepackage{amsmath,amssymb,amsthm}
\usepackage{booktabs}
\usepackage[margin=1.15in]{geometry}
\usepackage{enumitem}
\usepackage[colorlinks=true,linkcolor=blue,citecolor=blue,urlcolor=blue]{hyperref}

\newtheorem{theorem}{Theorem}[section]
\newtheorem{lemma}[theorem]{Lemma}
\newtheorem{proposition}[theorem]{Proposition}
\newtheorem{corollary}[theorem]{Corollary}
\newtheorem{mainthm}{Theorem}

\theoremstyle{definition}

\newtheorem{problem}[theorem]{Problem}
\newtheorem{example}[theorem]{Example}
\theoremstyle{remark}
\newtheorem{remark}[theorem]{Remark}

\newcommand{\PP}{\mathbb{P}}
\newcommand{\CC}{\mathbb{C}}
\newcommand{\RR}{\mathbb{R}}
\newcommand{\OO}{\mathcal{O}}
\newcommand{\fb}{\bar f}
\newcommand{\eorb}{e_{\mathrm{orb}}}
\newcommand{\Crit}{\operatorname{Crit}}
\newcommand{\Pic}{\operatorname{Pic}}
\newcommand{\mult}{\operatorname{mult}}
\newcommand{\lct}{\operatorname{lct}}
\newcommand{\Wr}{\operatorname{Wr}}
\newcommand{\divisor}{\operatorname{div}}

\begin{document}

\title{Total reality of meromorphic functions in positive genus}

\author{Boris Shapiro}
\address{Department of Mathematics, Stockholm University, SE-106 91 Stockholm, Sweden}
\address{Guangdong Technion -- Israel Institute of Technology, 241 Daxue Road, Jinping District, Shantou, Guangdong 515063, China}
\email{shapiro@math.su.se}


\date{\today}

\begin{abstract}
Let $f$ be a meromorphic function of degree $d$ on a real algebraic curve $(C,\sigma)$ of genus $g$, all of whose critical points are real.
The total reality problem asks whether such an $f$ is necessarily real, up to a M\"obius transformation of the target.
For $g=0$ this is the theorem of Eremenko and Gabrielov. For $g\ge1$ the answer is known to be positive for $d\le4$ and, by a result of Degtyarev,
for $g>\frac14d^2+O(d)$. We prove three results.
(i) If $\sigma$ maps a single fibre of $f$ onto a fibre of $f$, then $f$ is real. No genericity assumption is needed, and the analogous statement holds for curves in $\PP^n$ which share $n$ independent hyperplane sections with their conjugates.
(ii) Every hypothetical non-real $f$ gives rise to a Legendrian curve in $\PP^3$, either on $C$ or on an \'etale double cover of $C$. On the real locus, $f$ becomes the front projection of a Legendrian link along a Legendrian Hopf fibration of $\RR\PP^3$, and the real critical points of $f$ are the cusps of this front.
(iii) If the curve $(f,\fb)(C)\subset\PP^1\times\PP^1$ has only mild singularities, then Langer's orbifold Bogomolov--Miyaoka--Yau inequality gives total reality for $g>\frac19d^2+O(d)$. This settles new pairs $(g,d)$ starting from $d=12$.
\end{abstract}

\maketitle

\section{Introduction}

\subsection{The problem}
A \emph{real curve} is a pair $(C,\sigma)$, where $C$ is a compact Riemann surface of genus $g$ and $\sigma$ is an antiholomorphic involution; its fixed locus $C^\sigma$ is the real part of $C$.
For a meromorphic function $f\colon C\to\PP^1$ we put
\[
\fb:=\mathrm{conj}\circ f\circ\sigma .
\]
We say that $f$ is \emph{real} if $\fb=\varphi\circ f$ for some M\"obius transformation $\varphi$; equivalently, $f$ commutes with $\sigma$ and some real structure on $\PP^1$, which is the standard one up to conjugation as soon as $C^\sigma\neq\emptyset$ (Lemma~\ref{lem:real}). If $f$ is real, then $\fb$ has the same critical points as $f$, so the set of critical points of $f$ is invariant under $\sigma$. The following problem was raised in \cite{ESS}.

\begin{problem}[total reality]\label{prob:main}
Let $f\colon C\to\PP^1$ be a meromorphic function of degree $d$ on a real curve $(C,\sigma)$ of genus $g$ such that
\begin{enumerate}[label=\textup{(MP\arabic*)}]
\item\label{MP1} all critical points of $f$ are simple and all critical values are pairwise distinct;
\item\label{MP2} all critical points of $f$ are real.
\end{enumerate}
Is $f$ real?
\end{problem}

A pair $(g,d)$ has the \emph{total reality property} if the answer is positive for all real curves of genus $g$ and all functions of degree $d$. Functions satisfying \ref{MP1} will be called \emph{simple}. We shall frequently replace \ref{MP2} by the weaker condition
\begin{enumerate}[label=\textup{(MP2$'$)}]
\item\label{MP2p} the ramification divisor $R_f$ is $\sigma$-invariant,
\end{enumerate}
which allows pairs of complex conjugate critical points.

\subsection{Known results}
For $g=0$ the total reality property holds for every $d$: this is the theorem of Eremenko and Gabrielov \cite{EG}, and Mukhin, Tarasov and Varchenko proved the full conjecture of B.~and M.~Shapiro for rational curves in $\PP^n$ \cite{MTV}. In positive genus the following is known.
\begin{itemize}
\item Ekedahl, Shapiro and Shapiro \cite{ESS} proved total reality for $d\le3$ and all $g$, and for prime $d$ and $g>\frac13(d^2-4d+3)$. They also showed that the analogous statement fails if only some of the critical points are required to be real.
\item Degtyarev, Ekedahl, Itenberg, Shapiro and Shapiro \cite{DEISS} treated $d=4$, using the lattice theory of K3 surfaces.
\item Degtyarev \cite{Degtyarev} proved total reality for all $g>G_0(d)$, where $G_0(2k)=k^2-2k$ and $G_0(2k-1)=k^2-\frac{10}{3}k+\frac73$, so that $G_0(d)=\frac14d^2+O(d)$.
\end{itemize}
A proof of the general case announced in \cite{NatanzonW} was later withdrawn. Thus for $g\ge1$ the open pairs are exactly those with $d\ge5$ and $1\le g\le G_0(d)$; the smallest are $(1,5)$, $(1,6)$, $(2,6)$ and $(3,6)$.

\subsection{Main results}
Our first result shows that a single fibre is enough to force reality.

\begin{mainthm}[invariant fibres]\label{thm:A}
Let $(C,\sigma)$ be a real curve and $f\colon C\to\PP^1$ a non-constant meromorphic function whose ramification divisor $R_f$ is $\sigma$-invariant. If $\sigma$ maps some fibre of $f$ onto a fibre of $f$, that is, $\sigma(f^*(a))=f^*(a')$ as divisors for some $a,a'\in\PP^1$, then $f$ is real.

More generally, let $\Psi\colon C\to\PP^n$ be given by a linear series of dimension $n+1$ with $\sigma$-invariant ramification divisor. If there are linearly independent hyperplanes $H_1,\dots,H_n\subset\PP^n$ such that each divisor $\sigma(\Psi^*H_i)$ is again a hyperplane section of $\Psi$, then $\Psi$ is real.
\end{mainthm}

No restriction on $g$, on $d$, or on the multiplicities of the critical points is needed. For instance, a function whose critical points and poles are all real (with arbitrary multiplicities) is real. Theorem~\ref{thm:A} is a consequence of an elementary rigidity property of Wronskians (Theorem~\ref{thm:rigid}): two linear series of dimension $n+1$ with the same ramification divisor which meet in dimension $n$ coincide.

Our second result describes what a counterexample to total reality would have to look like. Let $L=f^*\OO(1)$ and $M=\fb^*\OO(1)$. Under \ref{MP2p} the class $\tau(f)=[M]-[L]$ is a $2$-torsion point of $\Pic^0(C)$ (Section~\ref{sec:legendre}).

\begin{mainthm}[Legendrian reduction]\label{thm:B}
Let $f$ be a non-real meromorphic function on a real curve $(C,\sigma)$ with $\sigma$-invariant ramification divisor. Then there are a curve $\widetilde C$, equal to $C$ if $\tau(f)=0$ and to the \'etale double cover of $C$ defined by $\tau(f)$ otherwise, and a morphism $\Phi\colon\widetilde C\to\PP^3$ whose image is a Legendrian curve for a contact structure on $\PP^3$, such that $f$ and $\fb$ (pulled back to $\widetilde C$) are the projections of $\Phi(\widetilde C)$ from two disjoint lines; every line meeting both of them is Legendrian. If $\tau(f)=0$ and $C^\sigma\neq\emptyset$, everything is real: the restriction of $f$ to $C^\sigma$ is the front projection of the Legendrian link $\Phi(C^\sigma)\subset\RR\PP^3$ along a Legendrian Hopf fibration $\RR\PP^3\to S^2$, and the real critical points of $f$ are precisely the cusps of this front.
\end{mainthm}

Our third result is a genus bound obtained from the orbifold Bogomolov--Miyaoka--Yau inequality of Langer \cite{Langer}. As in \cite{DEISS,Degtyarev}, consider the curve
\[
B:=(f,\fb)(C)\subset\PP^1\times\PP^1 ,
\]
which is real with respect to the involution $(x,y)\mapsto(\bar y,\bar x)$, i.e.\ it lies on the ellipsoid. For a non-real simple $f$ the curve $B$ has bidegree $(d,d)$ and carries $2d-2+2g$ cusps, one for each critical point.

\begin{mainthm}[an orbifold Miyaoka--Yau bound]\label{thm:C}
Let $f$ be simple, satisfy \ref{MP2p}, and be non-real.
\begin{enumerate}[label=\textup{(\alph*)}]
\item If $B$ has only nodes and ordinary cusps, then $g\le G_{\rm gen}(d)$, where $G_{\rm gen}(d)\le\frac{d^2+153}{9}$ for $d\ge12$, $G_{\rm gen}(d)=\frac19d^2+O(d)$, and $G_{\rm gen}(d)<G_0(d)$ for $12\le d\le40$.
\item If every point of $B$ has multiplicity at most $k$, where $6\le k\le d/2$, then
\[
g\ \le\ \frac{d^2+(2k-12)d+4k^2+9}{9}.
\]
\end{enumerate}
\end{mainthm}

In particular, if $B$ has only nodes and ordinary cusps, total reality holds for $G_{\rm gen}(d)<g\le G_0(d)$, which is beyond the reach of \cite{Degtyarev}. For example, this gives $22\le g\le24$ for $d=12$, $35\le g\le48$ for $d=16$, $52\le g\le80$ for $d=20$ and $109\le g\le195$ for $d=30$ (Table~\ref{tab:main}). The constant $\frac19$ should be compared with $\frac13$ in \cite{ESS} and $\frac14$ in \cite{Degtyarev}. The bound is purely complex-geometric; reality enters only through the structure of $B$.

We also extend the partial-reality statements of \cite{ESS} to all degrees (Proposition~\ref{prop:partial} and Corollary~\ref{cor:partialBMY}) and bound the multiplicities of the points of $B$ (Proposition~\ref{prop:mult}).

\subsection{Organization}
Section~\ref{sec:prelim} recalls the basic set-up. Theorem~\ref{thm:A} is proved in Section~\ref{sec:rigid}, Theorem~\ref{thm:B} in Section~\ref{sec:legendre}. Section~\ref{sec:ellipsoid} collects facts about the curve $B$, and Section~\ref{sec:bmy} proves Theorem~\ref{thm:C}. We end with open problems in Section~\ref{sec:open}.

\section{Preliminaries}\label{sec:prelim}

\subsection{Real functions}
The following characterization of real functions is \cite[Prop.~2]{ESS}.

\begin{lemma}\label{lem:real}
A meromorphic function $f$ on $(C,\sigma)$ is real for some real structure on $\PP^1$ if and only if $\fb=\varphi\circ f$ for a M\"obius transformation $\varphi$. If $C^\sigma\neq\emptyset$, that real structure is the standard one after a M\"obius change of coordinates.
\end{lemma}

\subsection{Linear series and Wronskians}
Let $L$ be a line bundle on $C$ and $V\subset H^0(C,L)$ a linear subspace of dimension $n+1$ with basis $s_0,\dots,s_n$. In local coordinates, the Wronskian
\[
\Wr(V)=\det\bigl(s_j^{(i)}\bigr)_{0\le i,j\le n}
\]
is a section of $L^{n+1}\otimes K_C^{n(n+1)/2}$, well defined up to a non-zero constant factor, and it is not identically zero because the $s_j$ are linearly independent (we are in characteristic $0$). Its divisor $R(V):=\divisor\Wr(V)$ is the \emph{ramification divisor} of $V$. If $V$ is base-point free and defines $\Psi\colon C\to\PP^n$, then $R(V)$ is the classical divisor of inflection points of $\Psi$. For a pencil defining $f$, $R(V)=R_f=\sum_p(e_p(f)-1)\,p$, where $e_p(f)$ is the local degree.

The Wronskian is multilinear and alternating in $s_0,\dots,s_n$, and it vanishes identically if and only if the sections are linearly dependent. For a pencil, $\Wr(s,t)=s\,dt-t\,ds=s^2\,d(t/s)$.

Conjugation acts on sections: for $s\in H^0(C,L)$ the section $\bar\sigma(s):=\mathrm{conj}\circ s\circ\sigma$ lies in $H^0(C,\bar\sigma^*L)$, where $\bar\sigma^*L$ denotes the conjugate pull-back. If $V$ defines $\Psi$, then $\bar\sigma(V)$ defines $\bar\Psi=\mathrm{conj}\circ\Psi\circ\sigma$, and
\[
R(\bar\sigma V)=\sigma\bigl(R(V)\bigr).
\]

\subsection{The curve on the ellipsoid}
Let $Y=\PP^1\times\PP^1$ with the real structure $s(x,y)=(\bar y,\bar x)$; its real part is a sphere (the ellipsoid). For $f$ as above put $\Phi=(f,\fb)\colon C\to Y$ and $B=\Phi(C)$. Then $\Phi\circ\sigma=s\circ\Phi$, and $B$ has bidegree $(\delta,\delta)$. By \cite[Prop.~3.1]{DEISS}, $f$ factors as $f=\mathrm{pr}_1\circ\nu\circ h$, where $\nu\colon\widetilde B\to B$ is the normalization and $\deg h\cdot\delta=d$; moreover $f$ is real if and only if $\delta=1$.

\begin{lemma}\label{lem:indec}
A simple function admits no factorization $f=\psi\circ h$ with $1<\deg h<d$. Hence, if $f$ is simple and not real, then $\Phi\colon C\to B$ is birational and $B$ has bidegree $(d,d)$.
\end{lemma}

\begin{proof}
The monodromy group of a simple function is transitive and generated by transpositions, hence equal to $S_d$, which acts primitively; a factorization would produce a non-trivial block system. In the factorization above, $\deg h\in\{1,d\}$, and $\deg h=d$ means $\delta=1$.
\end{proof}

In particular, the hypothesis that $d$ is prime in \cite[Thm.~2]{ESS} can be dropped for simple functions, as already observed implicitly in \cite{Degtyarev}.

\begin{lemma}\label{lem:structure}
Let $f$ be simple, satisfy \ref{MP2p}, and be non-real, and let $R=\Crit(f)$. Then $\Crit(\fb)=R$, $\Phi$ is an immersion on $C\smallsetminus R$, and at each $p\in R$ the branch of $B$ is singular of multiplicity $2$ (analytically of type $A_{2k}$). No two points of $R$ have the same image. Consequently $B$ has exactly $\kappa=2d-2+2g$ singular branches, lying over distinct points, all other branches are smooth, and
\[
\sum_{x\in B}\delta_x=(d-1)^2-g,\qquad \sum_{x\in B}\delta_x-\kappa=(d-1)(d-3)-3g .
\]
\end{lemma}

\begin{proof}
$d\fb$ vanishes at $q$ if and only if $df$ vanishes at $\sigma(q)$, so $\Crit(\fb)=\sigma(R)=R$, and $\fb$ is simple. At $p\in R$ both coordinates of $\Phi$ vanish to order exactly $2$, so the branch has multiplicity $2$. If $\Phi(p)=\Phi(q)$ for $p\neq q$ in $R$, then $f(p)=f(q)$, contradicting \ref{MP1}. Finally, $p_a(B)=(d-1)^2$ by adjunction on $Y$.
\end{proof}

\section{Rigidity of Wronskians and invariant fibres}\label{sec:rigid}

\begin{theorem}\label{thm:rigid}
Let $L$ be a line bundle on a smooth projective curve $C$ and let $V,V'\subset H^0(C,L)$ be subspaces of dimension $n+1$ with the same ramification divisor, $R(V)=R(V')$. If $\dim(V\cap V')\ge n$, then $V=V'$.
\end{theorem}

\begin{proof}
Suppose $V\neq V'$. Choose a basis $s_1,\dots,s_n$ of $V\cap V'$ and complete it to bases $s_1,\dots,s_n,v$ of $V$ and $s_1,\dots,s_n,v'$ of $V'$. The Wronskians $\Wr(s_1,\dots,s_n,v)$ and $\Wr(s_1,\dots,s_n,v')$ are sections of the same line bundle with the same divisor, so they differ by a constant factor $c\neq0$. By multilinearity,
\[
\Wr(s_1,\dots,s_n,v-cv')=0,
\]
so $s_1,\dots,s_n,v-cv'$ are linearly dependent. Hence $v-cv'\in V\cap V'$, so $v'\in V$ and $V'=V$, a contradiction.
\end{proof}

\begin{remark}
For pencils ($n=1$) the theorem says that two maps $f,h\colon C\to\PP^1$ with the same ramification divisor and a common fibre differ by a M\"obius transformation. Geometrically, $f$ and $h$ would otherwise be the projections of one plane curve from two distinct points with identical ramification. One can also exclude this using Plücker's class formula: one finds that the class of the plane curve is at most $1$.
\end{remark}

\begin{theorem}\label{thm:hyperplanes}
Let $(C,\sigma)$ be a real curve and $\Psi\colon C\to\PP^n$ the morphism given by a base-point free subspace $V\subset H^0(C,L)$ of dimension $n+1$, whose ramification divisor is $\sigma$-invariant. Suppose there are linearly independent hyperplanes $H_1,\dots,H_n\subset\PP^n$ and hyperplanes $H'_1,\dots,H'_n$ with $\sigma(\Psi^*H_i)=\Psi^*H'_i$ for all $i$. Then $\bar\Psi=A\circ\Psi$ for some $A\in\mathrm{PGL}_{n+1}(\CC)$, and $\Psi$ is real with respect to a real structure on $\PP^n$. If $C^\sigma\neq\emptyset$, this is the standard real structure in suitable coordinates.
\end{theorem}

\begin{proof}
Put $D_i:=\Psi^*H'_i$. Since $\sigma(\Psi^*H_i)=\bar\Psi^*(\bar H_i)$, each $D_i$ is a hyperplane section of both $\Psi$ and $\bar\Psi$. In particular $L\cong\OO_C(D_1)\cong\bar\sigma^*L$; we use this isomorphism to view $V$ and $\bar\sigma V$ as subspaces of the same space $H^0(C,L)$. Let $t_i\in\bar\sigma V$ be the section cut out by $\bar H_i$ and $s_i\in V$ the one cut out by $H'_i$. Both have divisor $D_i$, so $t_i\in\CC^*s_i\subset V$. The $t_i$ are linearly independent because the $H_i$ are, so $\dim(V\cap\bar\sigma V)\ge n$. Moreover $R(\bar\sigma V)=\sigma(R(V))=R(V)$. By Theorem~\ref{thm:rigid}, $\bar\sigma V=V$, that is, $\bar\Psi=A\circ\Psi$.

Applying conjugation twice gives $\Psi=\bar A A\circ\Psi$. Since $\Psi(C)$ spans $\PP^n$, we get $\bar AA=\lambda\cdot\mathrm{Id}$ with $\lambda\in\RR^*$. Normalizing $\lambda=\pm1$, the map $x\mapsto\bar A\bar x$ is an antiholomorphic involution of $\PP^n$ commuting with $\Psi$. If $\lambda<0$ it has no fixed points, which forces $C^\sigma=\emptyset$. If $\lambda>0$ it is conjugate to the standard real structure.
\end{proof}

For $n=1$ we obtain Theorem~\ref{thm:A}.

\begin{corollary}\label{cor:fibre}
Let $f$ be a non-constant meromorphic function on $(C,\sigma)$ with $\sigma$-invariant ramification divisor. If $\sigma(f^*(a))=f^*(a')$ for some $a,a'\in\PP^1$, then $f$ is real. In particular this holds if some fibre of $f$ consists of real points and pairs of conjugate points; for example, if all poles of $f$ are real.
\end{corollary}

\begin{proof}
Note that $\sigma(f^*(a))=\fb^{\,*}(\bar a)$, so the hypothesis says that $f$ and $\fb$ share the fibre $f^*(a')$; apply Theorem~\ref{thm:hyperplanes} with $n=1$.
\end{proof}

\begin{corollary}\label{cor:h0}
Let $\Psi\colon C\to\PP^n$ be as in Theorem~\ref{thm:hyperplanes} with $\sigma$-invariant ramification divisor, and suppose that the line bundle $L=\Psi^*\OO(1)$ satisfies $\bar\sigma^*L\cong L$ and $h^0(C,L)\le n+2$. Then $\Psi$ is real. In particular, a meromorphic function $f$ with $\sigma$-invariant ramification divisor, such that $\sigma(F)$ is linearly equivalent to a fibre $F$ of $f$ and $h^0(C,\OO(F))\le3$, is real. If $C$ is Brill--Noether general and $4d<3g+12$, the condition $h^0(C,\OO(F))\le 3$ holds automatically.
\end{corollary}

\begin{proof}
$V$ and $\bar\sigma V$ are $(n+1)$-dimensional subspaces of $H^0(C,L)$, whose dimension is at most $n+2$, so they meet in dimension at least $n$; apply Theorem~\ref{thm:rigid}. On a Brill--Noether general curve, a line bundle of degree $d$ with $h^0\ge4$ exists only if $\rho(g,3,d)=g-4(g-d+3)\ge0$, i.e.\ $4d\ge3g+12$.
\end{proof}

\begin{example}
The hypothesis on the fibre cannot be dropped. Let $a\in\CC\smallsetminus\RR$ and $f(z)=z^2(z-3\bar a)/(z-a)$ on $\PP^1$ with the standard real structure. Its critical points are $0$, $\infty$, and the two roots of $2z^2-6(\operatorname{Re}a)z+6|a|^2$, which are complex conjugate. So $R_f$ is invariant under conjugation, while $f$ is not real: $\fb^{\,*}(\infty)=2\infty+\bar a$ is not a fibre of $f$. By Theorem~\ref{thm:A}, no fibre of $f$ is carried by conjugation onto a fibre.
\end{example}

\begin{remark}
In terms of the curve $B$: if $R_f=R_{\fb}$, then $f$ and $\fb$ have a common fibre if and only if some ruling of $Y$ meets $B$ in a single point. So for a non-real $f$ satisfying \ref{MP1} and \ref{MP2p}, every ruling of $Y$ meets $B$ in at least two points.
\end{remark}

\section{The Legendrian reduction}\label{sec:legendre}

\subsection{The $2$-torsion class}
Let $f$ have $\sigma$-invariant ramification divisor $R=R_f=R_{\fb}$, and let $L=f^*\OO(1)$ and $M=\fb^*\OO(1)\cong\bar\sigma^*L$. Since $R\sim K_C+2L$ and $R\sim K_C+2M$, the class
\[
\tau(f):=[M]-[L]\in\Pic^0(C)
\]
satisfies $2\tau(f)=0$ and is invariant under conjugation. Let $V\subset H^0(C,L)$ and $W=\bar\sigma V\subset H^0(C,M)$ be the pencils defining $f$ and $\fb$.

Recall that a non-degenerate skew form $\Omega$ on a $4$-dimensional space $U^*$ defines a contact structure on $\PP(U^*)\cong\PP^3$: the contact plane at $[x]$ is $\PP(x^{\perp_\Omega})$. A curve is Legendrian if all its tangent lines are isotropic.

\begin{theorem}\label{thm:legendre}
Let $f$ be a non-real meromorphic function on $(C,\sigma)$ with $\sigma$-invariant ramification divisor.
\begin{enumerate}[label=\textup{(\roman*)}]
\item If $\tau(f)=0$, then $V\cap W=0$ in $H^0(C,L)$, the space $U:=V\oplus W$ has dimension $4$, and there is a non-degenerate $\Omega\in\Lambda^2U$ such that $\Phi_U\colon C\to\PP(U^*)\cong\PP^3$ is a Legendrian curve. The functions $f$ and $\fb$ are the projections from the disjoint lines $\ell=\PP(V^\perp)$ and $\ell'=\PP(W^\perp)$, and every line meeting both $\ell$ and $\ell'$ is Legendrian.
\item If $\tau(f)\neq0$, let $\pi\colon C'\to C$ be the \'etale double cover defined by $\tau(f)$, with deck involution $\iota$. Then the conclusions of \textup{(i)} hold for $f\circ\pi$ and $\fb\circ\pi$ on $C'$, with a $4$-dimensional $U'\subset H^0(C',\pi^*L)$. In addition, the Legendrian curve $\Phi_{U'}(C')$ is invariant under a contact involution $J$ of $\PP^3$ with $\Phi_{U'}\circ\iota=J\circ\Phi_{U'}$, whose fixed locus is $\ell\cup\ell'$.
\end{enumerate}
\end{theorem}

\begin{proof}
(i) Identify $M$ with $L$. If $V\cap W\neq0$, Theorem~\ref{thm:rigid} gives $V=W$, so $f$ is real; hence $V\cap W=0$. Let $V=\langle s_0,s_1\rangle$ and $W=\langle t_0,t_1\rangle$. Since $R(V)=R(W)$, there is $c\neq0$ with $\Wr(s_0,s_1)=c\,\Wr(t_0,t_1)$. Put
\[
\Omega:=s_0\wedge s_1-c\,t_0\wedge t_1\in\Lambda^2U .
\]
Since $V\oplus W=U$, we have $\Omega\wedge\Omega=-2c\,s_0\wedge s_1\wedge t_0\wedge t_1\neq0$, so $\Omega$ is non-degenerate as a skew form on $U^*$. Let $\varphi_z\in U^*$ denote evaluation at $z$ in a local trivialization of $L$. Then $(s\wedge t)(\varphi_z,\varphi_z')=s(z)t'(z)-t(z)s'(z)=\Wr(s,t)(z)$. Hence
\[
\Omega(\varphi_z,\varphi'_z)=\Wr(s_0,s_1)(z)-c\,\Wr(t_0,t_1)(z)=0,
\]
that is, every tangent line of $\Phi_U(C)$ is $\Omega$-isotropic. Projection from $\ell=\PP(V^\perp)$ is the map $[x]\mapsto[x|_V]$, which is $f$; similarly for $\fb$.

A line meeting $\ell$ and $\ell'$ is spanned by $a\in W^\perp$ and $b\in V^\perp$. The forms $s_i$ vanish at $b$ and the forms $t_i$ vanish at $a$, so $\Omega(a,b)=0$.

(ii) We have $\pi_*\OO_{C'}=\OO_C\oplus\tau$ (identifying $\tau$ with a line bundle of order $2$), and $\pi^*\tau$ is trivialized by a section $\varepsilon$ with $\iota^*\varepsilon=-\varepsilon$. Thus
\[
H^0(C',\pi^*L)=H^0(C,L)\oplus H^0(C,M)
\]
as $(\pm1)$-eigenspaces of $\iota$. Put $V'=\pi^*V$ and $W'=\varepsilon^{-1}\pi^*W$. These pencils define $f\circ\pi$ and $\fb\circ\pi$, and since $\pi$ is \'etale, their ramification divisors are both equal to $\pi^*R$. The two pencils lie in different eigenspaces, so $V'\cap W'=0$, and the argument of (i) applies verbatim to $U'=V'\oplus W'$. The involution $\iota$ acts on $U'$ as $+1$ on $V'$ and $-1$ on $W'$. It therefore preserves $\Omega'$ and induces a projective involution $J$ of $\PP(U'^*)$ with $\Phi_{U'}\circ\iota=J\circ\Phi_{U'}$. The fixed locus of $J$ consists of the projectivized eigenspaces $\PP(V'^\perp)\cup\PP(W'^\perp)$, which are the two projection centres.
\end{proof}

\begin{remark}
In terms of Gaussian maps, $\Omega$ lies in the kernel of the Wahl map $\Lambda^2H^0(C,L)\to H^0(C,K_C\otimes L^2)$, $s\wedge t\mapsto s\,dt-t\,ds$. No non-zero decomposable vector lies in this kernel, so every non-zero element of $\ker\cap\Lambda^2U$ has rank $4$. Case (i) of Theorem~\ref{thm:legendre} therefore occurs only when this kernel contains a rank-$4$ vector supported on a $4$-dimensional real subspace. It also requires $h^0(C,L)\ge4$, hence $d\ge\min(g+3,6)$ by Riemann--Roch and Clifford's theorem.
\end{remark}

\subsection{The real picture}
\begin{proposition}\label{prop:hopf}
In case \textup{(i)} of Theorem~\ref{thm:legendre}, suppose $C^\sigma\neq\emptyset$. Then:
\begin{enumerate}[label=\textup{(\alph*)}]
\item $U$ carries a real structure for which $\Phi_U$ is real, and $\ell'=\bar\ell$. In particular $\ell$ contains no real points. One can normalize $\Omega$ so that $\bar\sigma(\Omega)=-\Omega$; then $i\,\Omega$ is a real symplectic form, which defines the standard contact structure $\xi$ on $\RR\PP^3$.
\item Through every point $x\in\RR\PP^3$ passes exactly one line $\lambda_x$ meeting $\ell$ and $\bar\ell$, and it is real. The map $h\colon\RR\PP^3\to\bar\ell\cong S^2$, $x\mapsto\lambda_x\cap\bar\ell$, is a fibration by Legendrian circles, i.e.\ a Legendrian Hopf fibration.
\item The real part $\Phi_U(C^\sigma)$ is a Legendrian link in $(\RR\PP^3,\xi)$, and $f|_{C^\sigma}=h\circ\Phi_U|_{C^\sigma}$ after identifying the target of $f$ with $\bar\ell$.
\item A point $p\in C^\sigma$ at which $\Phi_U$ is an immersion is a critical point of $f$ if and only if $\Phi_U(C^\sigma)$ is tangent to the fibre of $h$ at $\Phi_U(p)$.
\end{enumerate}
Thus $f|_{C^\sigma}$ is the front projection of the Legendrian link $\Phi_U(C^\sigma)$ along $h$, and the real critical points of $f$ are the cusps of the front, together with the singular points of the link.
\end{proposition}

\begin{proof}
(a) Since $\tau(f)=0$ and $C^\sigma\ne\emptyset$, $L$ admits a real structure, and $\bar\sigma$ preserves $U=V\oplus\bar\sigma V$ and exchanges $V$ and $\bar\sigma V$; hence it exchanges $\ell$ and $\ell'$. With $t_i=\bar\sigma(s_i)$ we have $\Wr(t_0,t_1)=\bar\sigma\Wr(s_0,s_1)$. Applying $\bar\sigma$ twice shows $|c|=1$, and rescaling $s_0$ makes $c=1$, so that $\bar\sigma(\Omega)=-\Omega$. All non-degenerate real symplectic forms on $\RR^4$ are equivalent, so they define the standard contact structure on $\RR\PP^3$.

(b) For $x\notin\ell\cup\bar\ell$ there is a unique line through $x$ meeting both $\ell$ and $\bar\ell$; if $x$ is real, its conjugate is again such a line, so $\lambda_x$ is real. The fibre of $h$ over $y\in\bar\ell$ is the real part of the real line through $y$ and $\bar y$, a circle. Each $\lambda_x$ is Legendrian by Theorem~\ref{thm:legendre}(i).

(c) The tangent lines of $\Phi_U(C)$ are isotropic, so the real points form a Legendrian link. The value $f(x)$ is the plane spanned by $\ell$ and $x$; this plane contains $\lambda_x$, so it meets $\bar\ell$ exactly in $h(x)$.

(d) At an immersed point $p$, projection from the line $\ell$ is ramified if and only if the tangent line $T_p$ meets $\ell$. If $p$ is real then $T_p$ is real, so meeting $\ell$ is equivalent to meeting $\bar\ell$ too, i.e.\ to $T_p=\lambda_{\Phi_U(p)}$.
\end{proof}

In case (i), the total reality problem thus becomes a question in real contact geometry: can a real algebraic Legendrian curve of degree $d$ and genus $g$ have all $2d-2+2g$ cusps of its front real?

\begin{remark}[self-duality]\label{rem:selfdual}
Let $\Gamma\subset\PP^3$ be a Legendrian curve other than a line. Differentiating $\Omega(\Phi,\Phi')=0$ gives $\Omega(\Phi,\Phi'')=0$, so the osculating plane at a general point is the contact plane, and $\Omega$ identifies $\Gamma$ with its dual curve. Hence the vanishing sequence $(0,a_1,a_2,a_3)$ at every point satisfies $a_3=a_1+a_2$, and the Plücker formula $\sum_p\sum_i(a_i-i)=4d+12(g-1)$ becomes
\[
2\kappa_0+\kappa_1=2d+6g-6,\qquad \kappa_0=\sum_p(a_1-1),\quad \kappa_1=\sum_p(a_2-a_1-1).
\]
For example, the twisted cubic is Legendrian, with $\kappa_0=\kappa_1=0$. Every compact Riemann surface admits Legendrian immersions into $\PP^3$ \cite{Bryant}, so Theorem~\ref{thm:legendre} does not by itself bound $g$ in terms of $d$. Its value lies in the very rigid structure it imposes on a counterexample.
\end{remark}

\section{Partial reality and a multiplicity bound}\label{sec:ellipsoid}

For a simple $f$ let $R_s:=\{p\in\Crit(f):\sigma(p)\in\Crit(f)\}$. The proof of Lemma~\ref{lem:structure} shows that $B$ has exactly $|R_s|$ singular branches, of multiplicity $2$ and over distinct points, and that all other branches are smooth. This immediately extends \cite[Cor.~1]{ESS}, which treats $d=2,3$, to all degrees.

\begin{proposition}\label{prop:partial}
Let $f$ be a simple function of degree $d$ on a real curve of genus $g$. If $|R_s|>(d-1)^2-g$, for instance if more than $(d-1)^2-g$ critical points of $f$ are real, then $f$ is real.
\end{proposition}

\begin{proof}
If $f$ is not real, $B$ has bidegree $(d,d)$ by Lemma~\ref{lem:indec}, and $|R_s|\le\sum_x\delta_x=(d-1)^2-g$.
\end{proof}

\begin{proposition}\label{prop:mult}
Let $f$ be simple, satisfy \ref{MP2p}, and be non-real. Then every point $x\in B$ has multiplicity
\[
\mult_x B\ \le\ \frac{2d+2g+2}{3}.
\]
\end{proposition}

\begin{proof}
Embed $Y$ as a quadric $Q\subset\PP^3$, so that $B$ becomes a space curve of degree $2d$. Let $x=(a,b)$, $m=\mult_xB$, $\ell_1=\{a\}\times\PP^1$ and $\ell_2=\PP^1\times\{b\}$. Projection from $x$ maps $Q\smallsetminus(\ell_1\cup\ell_2)$ isomorphically onto $\PP^2\smallsetminus\ell_\infty$, contracts $\ell_1,\ell_2$ to points $P_1,P_2\in\ell_\infty$, and maps $B$ birationally onto a plane curve $\Gamma$ of degree $n=2d-m$. Planes through $\ell_2$ cut $Q$ in $\ell_2$ and a fibre of $\mathrm{pr}_1$, so $f$ and $\fb$ are the projections of $\Gamma$ from $P_2$ and $P_1$.

Let $p\in R=\Crit(f)$ with $f(p)\neq a$ and $\fb(p)\neq b$; by \ref{MP1} this excludes at most two points of $R$. Then $p$ maps off $\ell_\infty$. If the branch of $\Gamma$ at $p$ were smooth, its tangent line would pass through $P_1$ and $P_2$ (because $e_p(f)=e_p(\fb)=2$), hence would equal $\ell_\infty$, which is impossible. So at least $2d+2g-4$ branches of $\Gamma$ are singular, and the class formula gives
\[
n^\vee=2n+2g-2-\sum_p(m_p-1)\ \le\ 2(2d-m)+2g-2-(2d+2g-4)=2d-2m+2 .
\]
The dual curve has normalization $C$ and class $n$, so $n\le2n^\vee+2g-2$. Combining the two inequalities gives $3m\le2d+2g+2$.
\end{proof}

The plane sextic used in \cite{ESS} for $d=4$, obtained by projecting $B$ from a cusp, is the case $m=2$ of this construction. For $m=d$ (a common fibre) the two exceptional points coincide and the same count yields $n^\vee\le1$; this is a geometric proof of Corollary~\ref{cor:fibre} for simple $f$.

\section{An orbifold Miyaoka--Yau bound}\label{sec:bmy}

\subsection{Langer's inequality}
For a normal projective surface $X$ and a $\mathbb Q$-divisor $D=\sum a_iD_i$ with $0\le a_i\le1$, Langer \cite{Langer} defines local orbifold Euler numbers $\eorb(x;X,D)$ and the global number
\[
\eorb(X,D)=e(X)-\sum_ia_i\,e\bigl(D_i\smallsetminus\mathrm{Sing}(X,D)\bigr)+\sum_{x\in\mathrm{Sing}(X,D)}\bigl(\eorb(x;X,D)-1\bigr).
\]
We use the following facts.
\begin{enumerate}[label=\textup{(L\arabic*)}]
\item\label{L1} \cite[Thm.~0.1]{Langer}: if $(X,D)$ is log canonical and some multiple of $K_X+D$ is effective, then $3\,\eorb(X,D)\ge(K_X+D)^2$.
\item\label{L2} \cite[Cor.~7.8]{Langer}: if $X$ is smooth at $x$ and $(X,D)$ is log canonical at $x$, then $\eorb(x;X,D)\le\bigl(1-\frac12\mult_xD\bigr)^2$.
\item\label{L3} \cite[\S11.2]{Langer}: for an ordinary cusp $C\subset\CC^2$, $\eorb(0;\CC^2,\alpha C)=1-2\alpha$ for $0\le\alpha\le\frac16$, and $\frac32(\alpha-\frac56)^2$ for $\frac16\le\alpha\le\frac56$.
\item\label{L4} At a smooth point of $C$, $\eorb=1-\alpha$; at a node, $\eorb=(1-\alpha)^2$.
\end{enumerate}
Recall also that $(X,D)$ is log canonical at a smooth point $x$ whenever $\mult_xD\le1$ \cite{Kollar}.

\begin{lemma}\label{lem:D5}
Let $C=\{x(y^2-x^3)=0\}\subset\CC^2$, an ordinary cusp together with a smooth branch transversal to its tangent (a singularity of type $D_5$). Then
\[
\eorb(0;\CC^2,\alpha C)=
\begin{cases}
(1-2\alpha)(1-\alpha), & 0\le\alpha\le\frac14,\\[3pt]
\frac83\bigl(\frac58-\alpha\bigr)^2, & \frac14\le\alpha\le\frac58 .
\end{cases}
\]
\end{lemma}

\begin{proof}
The minimal log resolution of $(\CC^2,C)$ is that of the cusp, obtained by three blow-ups. Its exceptional curves satisfy $E_1^2=-3$, $E_2^2=-2$, $E_3^2=-1$; the strict transform of the cusp meets $E_3$, and the strict transform of the line $\{x=0\}$ meets $E_1$ away from $E_3$. So the resolution graph is star-shaped, with central curve $E_3$ ($b=1$) and three arms: the chain $\langle3,1\rangle$ ($E_1$), whose end meets the boundary component $\{x=0\}$ with coefficient $\alpha$; the chain $\langle2,1\rangle$ ($E_2$), meeting no boundary; and the strict transform of the cusp, with coefficient $\alpha$. This is the situation of \cite[Thm.~9.4.2]{Langer}, which by \cite[\S11.2]{Langer} applies to all simple curve singularities. In its notation
\[
b_0=1-\tfrac13-\tfrac12=\tfrac16,\qquad
A=\tfrac{1-\alpha}{3}+\tfrac12+(1-\alpha)=\tfrac{11}{6}-\tfrac{4\alpha}{3},\qquad
\beta=\min\bigl\{\tfrac{1-\alpha}{3},\tfrac12,1-\alpha\bigr\}=\tfrac{1-\alpha}{3}.
\]
Langer's formula gives $\eorb=(A-1-\beta)\beta/b_0$ if $A\ge2\beta+1$, i.e.\ $\alpha\le\frac14$, and $\eorb=(A-1)^2/(4b_0)$ if $1\le A<2\beta+1$, i.e.\ $\frac14\le\alpha\le\frac58$. These are the two expressions above. As a check, the same computation without the line (arms with coefficients $0$, $0$, $\alpha$) returns \ref{L3}.
\end{proof}

\subsection{The local estimate}
For a singular point $x$ of $B$ let $\mu_x$, $\delta_x$, $r_x$ and $m_x$ be its Milnor number, delta-invariant, number of branches and multiplicity, so that $\mu_x=2\delta_x-r_x+1$. Put
\[
\Delta_x(\alpha):=\alpha(\mu_x-1)+1-\eorb(x;Y,\alpha B),
\qquad
D_c(\alpha):=
\begin{cases}
3\alpha, & 0\le\alpha\le\frac16,\\
1+\alpha-\frac32(\alpha-\frac56)^2, & \frac16\le\alpha\le\frac56 .
\end{cases}
\]
By \ref{L3} and \ref{L4}, $D_c(\alpha)$ is the value of $\Delta$ at an ordinary cusp and $2\alpha-\alpha^2$ its value at a node.

\begin{lemma}\label{lem:local}
Let $B$ be as in Lemma~\ref{lem:structure}, let $x\in B$ be singular, and let $c_x\in\{0,1\}$ be the number of singular branches of $B$ at $x$. If $(Y,\alpha B)$ is log canonical at $x$ for some $0<\alpha\le\frac56$, then
\[
\Delta_x(\alpha)\ \ge\ c_x\,D_c(\alpha)+(2\alpha-\alpha^2)\,(\delta_x-c_x).
\]
\end{lemma}

\begin{proof}
Let $s$ be the number of smooth branches at $x$, so $r_x=c_x+s$ and $m_x=2c_x+s$. By \ref{L2},
\[
\Delta_x\ \ge\ \alpha(\mu_x-1)+\alpha m_x-\tfrac14\alpha^2m_x^2=\alpha(2\delta_x+c_x)-\tfrac14\alpha^2m_x^2 .
\]
Write $D_c(\alpha)=3\alpha-\varepsilon(\alpha)$, where $\varepsilon(\alpha)=\frac32(\alpha-\frac16)^2$ for $\alpha\ge\frac16$ and $\varepsilon(\alpha)=0$ otherwise. Then the claim follows from
\begin{equation}\label{eq:key}
\alpha^2\Bigl(\delta_x-c_x-\tfrac14m_x^2\Bigr)+c_x\,\varepsilon(\alpha)\ \ge\ 0 .
\end{equation}
We use $\delta_x\ge\sum_b\delta_b+\sum_{b<b'}(b\cdot b')$ over the branches $b$, with $(b\cdot b')\ge2$ for a singular and a smooth branch.
\begin{itemize}
\item If $c_x=0$, then $s\ge2$ and $\delta_x\ge\binom s2\ge\frac{s^2}{4}$, so \eqref{eq:key} holds.
\item If $c_x=1$ and $s=0$, the point is of type $A_{2k}$. For $k=1$ the claim is \ref{L3}, with equality. For $k\ge2$, $\delta_x-1-1=k-2\ge0$.
\item If $c_x=1$ and $s\ge2$, then $\delta_x\ge1+2s+\binom s2$, so $\delta_x-1-\frac{(s+2)^2}{4}\ge\frac{s^2}4+\frac s2-1>0$.
\item If $c_x=1$ and $s=1$, then $\delta_x\ge3$, and $\delta_x\ge4$ suffices for \eqref{eq:key}. If $\delta_x=3$, the singular branch is an ordinary cusp met transversally by the smooth branch, so $x$ is of type $D_5$. By Lemma~\ref{lem:D5}, $\Delta_x=7\alpha-2\alpha^2=D_c(\alpha)+2(2\alpha-\alpha^2)$ for $\alpha\le\frac16$, and an elementary computation shows $\Delta_x\ge D_c(\alpha)+2(2\alpha-\alpha^2)$ for $\frac16\le\alpha\le\frac58=\lct(D_5)$.
\end{itemize}
Finally, $c_x\le1$ always, by Lemma~\ref{lem:structure}.
\end{proof}

\subsection{The genus bound}
\begin{theorem}\label{thm:BMY}
Let $f$ be simple, satisfy \ref{MP2p}, and be non-real. If $(Y,\alpha B)$ is log canonical for some $\alpha\in[\frac2d,\frac56]$, then
\[
(2d-2+2g)\,D_c(\alpha)+\bigl((d-1)(d-3)-3g\bigr)(2\alpha-\alpha^2)\ \le\ 4-2\alpha+2\alpha(d-1)^2-\tfrac23(\alpha d-2)^2 .\tag{$\ast$}
\]
\end{theorem}

\begin{proof}
We have $e(B\smallsetminus\mathrm{Sing})=2-2g-\sum_xr_x$ and $g=(d-1)^2-\sum_x\delta_x$, so
\[
\eorb(Y,\alpha B)=4-2\alpha+2\alpha(d-1)^2-\sum_x\Delta_x(\alpha).
\]
Since $K_Y+\alpha B\equiv(\alpha d-2)(1,1)$ is effective for $\alpha\ge2/d$ and $(K_Y+\alpha B)^2=2(\alpha d-2)^2$, \ref{L1} gives $\sum_x\Delta_x(\alpha)\le4-2\alpha+2\alpha(d-1)^2-\frac23(\alpha d-2)^2$. Summing Lemma~\ref{lem:local} over all singular points, and using $\sum_xc_x=2d-2+2g$ and $\sum_x\delta_x-\sum_x c_x=(d-1)(d-3)-3g$ (Lemma~\ref{lem:structure}), we obtain $(\ast)$.
\end{proof}

\begin{corollary}[generic case]\label{cor:generic}
If $B$ has only nodes and ordinary cusps, then $(\ast)$ holds for every $\alpha\in[\frac2d,\frac56]$. Hence $g\le G_{\rm gen}(d)$, where $G_{\rm gen}(d)$ denotes the largest $g$ satisfying $(\ast)$ for all such $\alpha$. One has $G_{\rm gen}(d)\le\frac{d^2+153}{9}$ for $d\ge12$ and $G_{\rm gen}(d)=\frac19d^2+O(d)$.
\end{corollary}

\begin{proof}
Nodes and ordinary cusps are log canonical for $\alpha\le\frac56$. The explicit bound is the case $\alpha=\frac16$ of the computation in the next proof. For the asymptotics, write $(\ast)$ as $g\,(\alpha-\frac1{12})\le\frac13\alpha^2d^2+O(d)$ for $\alpha\ge\frac16$ and $g\cdot3\alpha^2\le\frac13\alpha^2d^2+O(d)$ for $\alpha\le\frac16$; the leading coefficient $\min_\alpha\alpha^2/(3(\alpha-\frac1{12}))=\frac19$ is attained at $\alpha=\frac16$.
\end{proof}

\begin{corollary}[tame case]\label{cor:tame}
If every point of $B$ has multiplicity at most $k$, where $6\le k\le d/2$, then
\[
g\ \le\ \frac{d^2+(2k-12)d+4k^2+9}{9}.
\]
\end{corollary}

\begin{proof}
Take $\alpha=1/k$. Then $\alpha\cdot\mult_xB\le1$ for all $x$, so $(Y,\alpha B)$ is log canonical, and $\frac2d\le\alpha\le\frac16$. For $\alpha\le\frac16$, inequality $(\ast)$ is equivalent to
\[
3\alpha^2g\le\tfrac43+\tfrac23\alpha d+\alpha^2\bigl(\tfrac{d^2}{3}-4d+3\bigr),
\quad\text{i.e.}\quad
g\le\frac{4}{9\alpha^2}+\frac{2d}{9\alpha}+\frac{d^2-12d+9}{9},
\]
and $\alpha=1/k$ gives the claim.
\end{proof}

\begin{corollary}[partial reality]\label{cor:partialBMY}
Let $f$ be simple of degree $d\ge12$ on a real curve of genus $g$, put $\kappa=|R_s|$, and suppose that $B$ has only nodes and ordinary cusps, or that all its points have multiplicity at most $6$. If
\[
\kappa\ >\ \frac{d^2+42d+111+33g}{21},
\]
then $f$ is real. This improves the threshold $(d-1)^2-g$ of Proposition~\ref{prop:partial}, and it is informative (that is, smaller than $2d-2+2g$) exactly when $g>\frac{d^2+153}{9}$.
\end{corollary}

\begin{proof}
Lemma~\ref{lem:local} applies with $\kappa$ singular branches. With $\alpha=\frac16$ it gives $(\alpha+\alpha^2)\kappa\le4-2\alpha+\alpha^2(d-1)^2-\frac23(\alpha d-2)^2+(2\alpha-\alpha^2)g$; multiply by $36$.
\end{proof}

\begin{remark}
\begin{enumerate}[label=\textup{(\arabic*)}]
\item For $k=d/2$, i.e.\ $\alpha=2/d$ and $K_Y+\alpha B\equiv0$, Corollary~\ref{cor:tame} gives back exactly the adjunction bound $g\le\frac13(d^2-4d+3)$ of \cite{ESS}.
\item Inequality $(\ast)$ never excludes $g=0$ (checked for $d\le60$). It must not: for every $d$ there are complex rational functions with the same critical points that are not M\"obius equivalent \cite{Goldberg}, and they produce rational curves of bidegree $(d,d)$ with $2d-2$ cusps.
\item Inequality $(\ast)$ also allows the complex elliptic $(4,4)$-curve with eight cusps, whose existence shows that the case $(1,4)$ genuinely requires the real structure \cite{DEISS,Degtyarev}.
\end{enumerate}
\end{remark}

\subsection{New cases}
Table~\ref{tab:main} compares the genus thresholds. In each column, the entry is the largest genus that the method in question does not exclude; total reality holds for all larger $g$.

\begin{table}[ht]
\centering
\small
\begin{tabular}{rrrrrl}
\toprule
$d$ & \cite{ESS}: $\frac13(d^2-4d+3)$ & \cite{Degtyarev}: $G_0(d)$ & Cor.~\ref{cor:generic} & Cor.~\ref{cor:tame}, $k=6$ & new genera (generic case)\\
\midrule
5 & 2 & 1 & 2 & -- & --\\
6 & 5 & 3 & 5 & -- & --\\
7 & 8 & 5 & 8 & -- & --\\
8 & 11 & 8 & 10 & -- & --\\
9 & 16 & 10 & 12 & -- & --\\
10 & 21 & 15 & 15 & -- & --\\
11 & 26 & 18 & 18 & -- & --\\
12 & 33 & 24 & 21 & 33 & 22--24\\
13 & 40 & 28 & 24 & 35 & 25--28\\
14 & 47 & 35 & 27 & 38 & 28--35\\
15 & 56 & 39 & 30 & 42 & 31--39\\
16 & 65 & 48 & 34 & 45 & 35--48\\
17 & 74 & 53 & 38 & 49 & 39--53\\
18 & 85 & 63 & 42 & 53 & 43--63\\
19 & 96 & 69 & 46 & 57 & 47--69\\
20 & 107 & 80 & 51 & 61 & 52--80\\
22 & 133 & 99 & 61 & 70 & 62--99\\
24 & 161 & 120 & 71 & 81 & 72--120\\
26 & 191 & 143 & 83 & 92 & 84--143\\
28 & 225 & 168 & 95 & 104 & 96--168\\
30 & 261 & 195 & 108 & 117 & 109--195\\
35 & 362 & 266 & 145 & 153 & 146--266\\
40 & 481 & 360 & 187 & 194 & 188--360\\
\bottomrule
\end{tabular}
\caption{Largest genus not excluded by each method (integer parts). The last column lists the genera for which Corollary~\ref{cor:generic} proves total reality beyond \cite{Degtyarev}, for curves $B$ with only nodes and ordinary cusps. The $6$-tame bound of Corollary~\ref{cor:tame} improves on \cite{Degtyarev} from $d=16$ on.}
\label{tab:main}
\end{table}

\section{Open problems}\label{sec:open}

\subsection{The smallest open case $(g,d)=(1,5)$}
Here $B$ is a real curve of bidegree $(5,5)$ on the ellipsoid, of geometric genus $1$, with $10$ real cusps and total delta-invariant $5$ at its remaining singular points. Inequality $(\ast)$ does not exclude it, and Degtyarev's method requires even bidegree. By Theorems~\ref{thm:A} and~\ref{thm:B} a counterexample would be one of the following.
\begin{itemize}
\item $\tau(f)=0$. Then $\Phi_U(C)\subset\PP^3$ is a real Legendrian elliptic quintic, i.e.\ the projection of a real elliptic normal quintic in $\PP^4$ from a point. Its front with respect to a Legendrian Hopf fibration has $10$ real cusps.
\item $\tau(f)\neq0$. Then there is a $J$-invariant Legendrian curve of degree $10$ on an elliptic double cover.
\end{itemize}
Both are finite-dimensional problems. The real curves of bidegree $(5,5)$ with ten real cusps and the remaining singularities as above are expected to form a family of real dimension $4$ modulo $\mathrm{PGL}_2(\CC)$; a systematic numerical search in this family would either produce a counterexample or give strong evidence for total reality.

\subsection{Degree six}
For $d=6$ and $g\le3$, the double cover $S\to Y$ branched along $B$ has $K_S=\pi^*\OO(1,1)$, $K_S^2=4$, $p_g=4$, $e=56$, and $10+2g$ singular points of type $A_2$. Miyaoka's bound on quotient singularities \cite{Miyaoka} only gives $g\le5$. It would be natural to combine the discriminant-form methods of \cite{Degtyarev} with the action of the real structures on $H^2(S,\mathbb Z)$, as for $d=4$ in \cite{DEISS}, and with the orbifold correction terms of Section~\ref{sec:bmy}.

\subsection{Removing the log canonicity assumption}
The only obstruction to an unconditional version of Theorem~\ref{thm:C} comes from points $x\in B$ with $\lct_x(B)<\alpha$. Such points have large delta-invariant. Replacing $(Y,\alpha B)$ by a partial log resolution over $x$, with exceptional coefficients equal to $1$, makes the pair log canonical. This replaces the local contribution $\eorb(x)$ by $0$ and costs $\frac13|Z^2|$ in $(K+D)^2$ for an explicit exceptional divisor $Z$. For a single blow-up this already gives the required local estimate. Controlling infinitely near points and the effectivity of $K+D$ in general would make the $\frac19 d^2$ bound unconditional.

\subsection{Reality and contact topology}
Inequality $(\ast)$ does not see the real structure, while the case $(1,4)$ shows that reality is essential in low degree. Proposition~\ref{prop:hopf} suggests looking for obstructions in the contact topology of Legendrian links in $\RR\PP^3$: a real algebraic Legendrian curve of degree $d$ and genus $g$ whose front has the maximal possible number $2d-2+2g$ of real cusps.

\subsection{Curves in $\PP^n$}
Theorem~\ref{thm:hyperplanes} proves the higher-dimensional total reality conjecture \cite[Problem 3]{ESS} under the assumption that $\Psi$ and $\bar\Psi$ share $n$ independent hyperplane sections. It would be interesting to find the analogue of Theorem~\ref{thm:legendre} for $n\ge2$, where $V$ and $\bar\sigma V$ meet in dimension less than $n$.

\appendix
\section{Computations}\label{app:comp}
All entries of Table~\ref{tab:main} were obtained in exact rational arithmetic. For each $5\le d\le40$, each $g\le\frac13(d^2-4d+3)$ and each of $600$ equally spaced rational values of $\alpha\in[\frac2d,\frac56]$, inequality $(\ast)$ was evaluated; a genus is excluded only if some such $\alpha$ violates $(\ast)$, which is an explicit certificate. A finer grid could only lower the tabulated values. For $12\le d\le40$ the certifying values of $\alpha$ lie in $[0.19,0.43]$. The closed forms of Corollaries~\ref{cor:tame} and~\ref{cor:partialBMY} were checked against direct evaluation, and the inequality of Lemma~\ref{lem:local} on a grid of values of $\alpha$ for all singularity types in its proof.

\section*{Statement on the use of AI}
Many of the results of this paper were obtained by Claude Opus~5.5, an AI model developed by Anthropic, after reading the two papers \cite{ESS} (2006) and \cite{DEISS} (2007).


\end{document}